\documentclass[11pt,a4paper]{article}
\usepackage[textwidth=143mm,textheight=218mm,centering,a4paper]{geometry}
\usepackage{amsmath,amssymb,amsthm}
\ifdefined\XeTeXversion
  \DeclareFontShape{TU}{lmr}{m}{n}{<->"[lmroman10-regular]:mapping=tex-text;"}{}
  \DeclareFontShape{TU}{lmr}{b}{n}{<->"[lmroman10-bold]:mapping=tex-text;"}{}
  \DeclareFontShape{TU}{lmss}{m}{n}{<->"[lmsans10-regular]:mapping=tex-text;"}{}
  \DeclareFontShape{TU}{lmr}{m}{it}{<->"[lmroman10-italic]:mapping=tex-text;"}{}
\fi
\DeclareFontShape{OMX}{cmex}{m}{n}{<->cmex10}{}
\DeclareFontShape{OMS}{cmsy}{m}{n}{<-7.5>cmsy7<7.5-9>cmsy8<9->cmsy10}{}
\usepackage[hidelinks]{hyperref}
\newtheorem{theorem}{Theorem}
\newtheorem{lemma}[theorem]{Lemma}
\newtheorem{proposition}[theorem]{Proposition}
\newtheorem{corollary}[theorem]{Corollary}
\theoremstyle{remark}

\newcommand{\G}{\mathcal G}
\hypersetup{pdftitle={Mean-Field Error Bounds for Random Batch Particle Systems with Signal-Dependent Diffusion},pdfauthor={AAA and BBB}}
\newcommand{\R}{\mathbb R}
\newcommand{\E}{\mathbb E}
\newcommand{\Prb}{\mathbb P}
\newcommand{\dd}{\mathrm d}
\newcommand{\Lip}{\operatorname{Lip}}
\newcommand{\one}{\mathbf 1}
\newcommand{\ee}{\widetilde e}
\newcommand{\code}[1]{\textnormal{\small\sffamily\let\oldus\_\def\_{\oldus\allowbreak}#1}}
\title{Mean-Field Error Bounds for Random Batch Particle Systems with Signal-Dependent Diffusion}
\author{Jingyuan Hu, Yueying Yang, Li Chen and Zhiwen Zhang}
\date{}
\begin{document}
\maketitle

\begin{abstract}
We study Brownian particles whose diffusivity depends on an elliptic signal. Each particle evaluates a mollified potential on its current random batch. We compare its trajectory with a particle driven by the same Brownian motion and the corresponding mean-field signal. For batches of order \(N^\rho\) and a mollification length \(N^{-\beta}\), we give algebraic bounds in probability for the maximum trajectory error, uniformly in the interval between refreshes. The proof estimates a stopped power mean and recovers the first crossing of the maximum from its value at the stopping time. We obtain weak estimates for finite marginals relative to the product law at the same mollification length. The potentials include Newtonian and screened Newtonian signals. For the unscreened planar logarithm with finite initial moments of all orders, the exponential response allows strengths up to \(4\pi\), including the endpoint. A bounded nonnegative Lipschitz response allows every fixed positive strength.
\end{abstract}


\section{Introduction}

A particle that senses its environment can change the rate at which it moves without selecting a preferred direction. Write \(u_t(x)\) for its spatial density and \(v_t(x)\) for the signal at \(x\in\R^d\), where \(d\ge2\). We consider the instantaneous signal and density evolution
\begin{equation}\label{pde}
 v_t(x)=\int_{\R^d}K(x-y)u_t(y)\dd y,\qquad
 \partial_t u_t=\Delta\big((1+g(v_t))u_t\big),\qquad u|_{t=0}=u_0.
\end{equation}
Here \(K\) is a scalar potential and \(g\) is a nonnegative response. Given the signal, the stochastic equation for a particle has zero drift and scalar Brownian amplitude
\begin{equation}\label{amp}
 A(v)=\sqrt{2+2g(v)}.
\end{equation}
For a smooth compactly supported test function \(\phi\), the generator at time \(t\) acts by \((1+g(v_t))\Delta\phi\). Taking its adjoint explains the position of the product inside the Laplacian in \eqref{pde}. In the screened example \(v_t=\chi(I-\Delta)^{-1}u_t\), the elliptic equation is \(v_t-\Delta v_t=\chi u_t\). In the Newtonian example it is \(-\Delta v_t=\chi u_t\), with the choice of Green function specified below. In both examples the quantity entering \eqref{amp} is the value of the potential itself.

\paragraph{Local sensing and the macroscopic flux.}
In the classical chemotaxis equations of Keller and Segel \cite{KS}, a directed flux responds to the spatial variation of a signal. In \eqref{pde} the particle can respond by changing only its rate of motion. Othmer and Stevens \cite{OS} distinguished random walks governed by the signal at the departure site from rules that compare different sites. For differentiable \(g\), the flux in \eqref{pde} is
\[
 -(1+g(v))\nabla u-u g'(v)\nabla v.
\]
When \(g\) is decreasing, the second term points up the signal gradient. Both terms arise from a single scalar diffusivity. The observations of Liu et al.\ \cite{Liu} on stripe formation in a growing bacterial population and the model of Fu et al.\ \cite{Fu} illustrate how a local change of motility can sustain spatial structure. Jin, Kim and Wang \cite{JKW} studied the competition between density-suppressed motility and logistic growth. We consider the mass-conserving evolution, which allows us to interpret \(u_t\) as a probability density.

For a positive motility, the main analytical distinction is whether it can approach zero at large signal values. On bounded domains, Tao and Winkler \cite{TW} obtained global bounded classical solutions in two dimensions for uniformly positive motilities under regularity assumptions. Fujie and Jiang studied the elliptic signal equation \cite{FJ1} and developed comparison arguments for an evolving signal \cite{FJ2} that prevent finite-time degeneracy even for motilities tending to zero. For algebraically decreasing motilities, Jiang \cite{Jiang} established boundedness and exponential stabilization in a parabolic--elliptic setting. Xiao and Jiang \cite{XJ} treated non-monotone motilities in the fully parabolic problem. Herda, Trescases and Zurek \cite{HTZ} proved convergence of a finite volume approximation that also captures the quasi-stationary signal limit.

For the purely exponential motility, Jin and Wang \cite{JW} found a critical-mass phenomenon in two dimensions. Burger, Lauren\c{c}ot and Trescases \cite{BLT} showed how the local sensing dynamics can delay blow-up to infinite time despite sharing an entropy with the minimal Keller--Segel system. Fujie and Senba \cite{FS} studied global existence and infinite-time growth in higher dimensions. In \eqref{pde} the additional unit diffusivity gives a uniform lower bound. A different issue arises on the whole plane, where an unscreened signal can be arbitrarily negative and the exponential response can grow at infinity. The restriction on the signal strength in \eqref{planar} below comes from the second-moment estimate \eqref{jensen} for this growth.

\subsection{The particle approximation and its reference}

A fully interacting approximation replaces the convolution in \eqref{pde} by an empirical average. For positions \(x=(x_1,\ldots,x_N)\) it uses the signal
\[
 \frac{1}{N-1}\sum_{a\ne i}K(x_i-x_a)
\]
for particle \(i\). Computing all these signals costs order \(N^2\) pair evaluations. A random partition into batches of size \(p\) reduces the count to order \(Np\). All particles continue to move throughout a batch interval. Only the list of partners changes at a refresh. This is the random batch construction of Jin, Li and Liu \cite{JLL}, here applied to the signal inside a diffusion coefficient.

For \(p\mid N\), \(2\le p\le N\), fix a time interval \(\tau>0\) between refreshes. At each \(k\tau\), \(k=0,1,\ldots\), draw a uniform partition of \(\{1,\ldots,N\}\) into sets of size \(p\), independently of the preceding partitions, initial positions and Brownian motions. Let \(B_t(i)\) be the set containing \(i\) in the partition used on \([k\tau,(k+1)\tau)\). For a function \(H\) of a displacement put
\begin{equation}\label{row}
 Q_i^t H(x)=\frac{1}{p-1}\sum_{a\in B_t(i)\setminus\{i\}}H(x_i-x_a).
\end{equation}
Partners belong to the same set, so that \(a\in B_t(i)\) if and only if \(i\in B_t(a)\). This elementary symmetry enters the trajectory estimate even for a potential with no symmetry of its own.

For a singular signal we specify its resolution before applying the response. Take a nonnegative smooth function \(j\) supported in the unit ball with integral one. For a fixed \(\beta>0\) let
\begin{equation}\label{moll}
 \varepsilon=N^{-\beta},\qquad
 K^\varepsilon(x)=\int_{\R^d}j(z)K(x-\varepsilon z)\dd z .
\end{equation}
Let \(\xi_1,\ldots,\xi_N\) be independent with density \(u_0\) and let \(W_1,\ldots,W_N\) be independent standard \(d\)-dimensional Brownian motions, independent of the initial positions. The mollified random batch system is
\begin{equation}\label{rbm}
 \widetilde X_i(t)=\xi_i+
 \int_0^t A\big(Q_i^r K^\varepsilon(\widetilde X(r))\big)\dd W_i(r),
 \qquad 1\le i\le N .
\end{equation}
In particular the partners first contribute their potentials to a scalar average. Applying \(A\) separately to the pair potentials and then averaging would produce a different diffusion matrix.

The continuum comparison uses the same \(K^\varepsilon\) in \eqref{pde}. Write \(u_t^\varepsilon\) for its probability density and
\begin{equation}\label{conv}
 v_t^\varepsilon(x)=\int_{\R^d}K^\varepsilon(x-y)u_t^\varepsilon(y)\dd y .
\end{equation}
Use the initial position and Brownian motion of particle \(i\) a second time to define its reference particle,
\begin{equation}\label{ref}
 \overline X_i(t)=\xi_i+
 \int_0^t A\big(v_r^\varepsilon(\overline X_i(r))\big)\dd W_i(r),
 \qquad \mathcal L(\overline X_i(t))=u_t^\varepsilon(x)\dd x .
\end{equation}
Reference trajectories are independent across labels and independent of the sequence of partitions. At each fixed time their positions are identically distributed. In contrast, the two positions with the same label in \eqref{rbm} and \eqref{ref} share all their Brownian increments. Write
\[
 \ee_i(t)=\widetilde X_i(t)-\overline X_i(t).
\]
Our object of study is the maximum of these displacements throughout a prescribed time interval. No continuum bias between the equations with \(K^\varepsilon\) and \(K\) enters this displacement.

For the screened case, the two deterministic equations underlying \eqref{ref} can be written together as
\[
 \partial_tu^\varepsilon=\Delta\big((1+g(v^\varepsilon))u^\varepsilon\big),
 \qquad (I-\Delta)v^\varepsilon=\chi\, j_\varepsilon*u^\varepsilon,
 \qquad j_\varepsilon(x)=\varepsilon^{-d}j(x/\varepsilon).
\]
Thus two distinct comparisons arise. The first is between the batch signal and \(K^\varepsilon*u^\varepsilon\), with both signals evaluated at the same spatial resolution. The second is between the continuum laws at resolutions \(\varepsilon\) and zero. Our trajectory theorem estimates the first comparison. Section~\ref{laws} identifies the additional input that would give the second.

\paragraph{From particle systems to local sensing.}
The nonlinear diffusion in \eqref{ref} belongs to the class of law-dependent processes introduced by McKean \cite{McK}. The simultaneous construction of interacting particles and independent copies of the limiting process is a classical way to prove propagation of chaos \cite{Szn}. For two classes of Lipschitz coefficients with nonlinear dependence on the law, Zhang, Song and Zhu \cite{ZS} obtain a strong rate of order \(N^{-1/2}\) by estimating conditional sample moments. In \eqref{rbm} a direct use of a global Lipschitz constant would bring in the largest slope of \(K^\varepsilon\), which may grow like \(\varepsilon^{1-d}\). We will instead estimate the slopes seen by the reference particles.

The dependence of the interaction scale on the particle number goes back to Oelschl\"ager's law of large numbers for moderately interacting diffusions \cite{Oel}. Stevens \cite{Stevens} used moderate interactions to derive chemotaxis equations. A related distinction between two microscopic descriptions occurs in population cross-diffusion. Chen, Daus, Holzinger and J\"ungel \cite{CDHJ} put nonlinear interactions in the diffusion coefficients and first obtained an intermediate nonlocal system. Li, Chen and Zhang \cite{LCZ} treated a nonlocal cross-diffusion system with interactions in the drift, using a stopped comparison at an algebraic mollification scale. Here the mollification resolves a singular potential which remains nonlocal in the limit.

The closest fully interacting systems are those of Bol, Chen and Li \cite{BCL}, Wang, Li and Huang \cite{WLH}, and Bol and Chen \cite{BC}. All three concern the planar screened signal and the diffusivity \(1+e^{-v}\). Bol, Chen and Li established continuum estimates on the whole plane and a particle approximation at a logarithmic scale. Wang, Li and Huang obtained convergence in probability at an algebraic scale using stopping times and derived strong propagation of chaos by relative entropy. Bol and Chen stopped a power mean of the displacements and related its convergence to that of the maximum. For the comparison with the regularized law, Theorem~1 of \cite{BC} permits \(0<\alpha<1/2\) and \(0<\beta<\alpha/2\) in the notation of this paper. Their bound is uniform in the observation time, with the supremum over time outside the probability.

Two features of our comparison will be important. In \cite{BC,WLH} the empirical potential includes the tagged particle. Excluding it in \eqref{row} makes the reference sample mean conditionally unbiased for \eqref{conv} at every batch size, given the partition and the tagged reference position. Moreover, we stop at the first crossing by \emph{any} label and then estimate the average moment of the stopped displacements. This puts the time supremum inside the event in \eqref{target}. For the planar screened example with \(p=N\), the two exponents \(\alpha\) and \(\beta\) may each be chosen anywhere in \((0,1/2)\), subject to the solution hypotheses below. The estimate compares trajectories at the same resolution. Identifying the unregularized limit requires a further continuum comparison.

\paragraph{Singular drift and signal-dependent diffusion.}
In the classical planar Keller--Segel particle system the singular force acts in the drift. Fournier and Jourdain \cite{FJ} analyzed collisions for the unregularized particle system and obtained subsequential convergence in a very subcritical regime. Liu and Yang \cite{LY} proved propagation of chaos with a logarithmic cutoff, while Ca\~nizares Garc\'ia and Pickl \cite{CGP} controlled the maximal trajectory error with an algebraic cutoff in the subcritical regime. Olivera, Richard and Toma\v{s}evi\'c \cite{ORT} obtained quantitative estimates for empirical measures with singular drift kernels, including Keller--Segel kernels. For moderately regularized Riesz interactions, Chen, Holzinger and J\"ungel \cite{CHJ} separated the empirical fluctuation on independent particles from the error due to changing the particle configuration. We use this separation in Section~\ref{ideas}.

For random batches with a mollified Coulomb drift, Hu, Yang, Chen and Zhang \cite{HY} exploit cancellation in the time integral of the sampling error by tracking the time spent with each partner. In our coupling the Brownian amplitudes differ. For square-integrable integrands, It\^o's isometry makes the mean square displacement proportional to the time integral of the expected \emph{squared} amplitude difference. Thus an unbiased signal estimate can still contribute to the error through its variance. This distinction explains the role of the number of partners in Theorem~\ref{main}.

\paragraph{What is averaged over a batch.}
For the original random batch dynamics \cite{JLL}, Jin and Li \cite{JL} identified the discrete-time mean-field limit at fixed batch size and studied its approach to a nonlinear Fokker--Planck equation as the refresh interval decreases. Jin, Li and Liu \cite{JLL2} obtained strong and weak error estimates for particles with different species and weights. Huang, Jin and Li \cite{HJL} estimated the relative entropy per particle uniformly in time for drift interactions. Li, Wang and Jin \cite{LWJ} used the hierarchy of marginal equations to track the dependence on the number of observed particles, the system size and the refresh interval.

The form of the noise matters for this approximation. Daus, Fellner and J\"ungel \cite[Section~5]{DFJ} distinguished multiplicative noise depending on the particle's own position from diffusion coefficients depending on other particles. Guo, He and Li \cite{GHL} analyzed random batches for McKean--Vlasov equations with interactions in the diffusion and identified an error contribution which persists at fixed batch size as the time step decreases. We let the batch size grow with \(N\) and allow any refresh interval. To do so while the potential becomes singular, we keep separate estimates for the variance and the largest possible size of a single reference observation.

\subsection{Hypotheses and trajectory estimate}

Fix \(T>0\). Throughout, \(u_0\) is a measurable nonnegative density of mass one. We take continuous adapted solutions of \eqref{rbm} and \eqref{ref} on a common filtered probability space. Brownian increments after a deterministic time are independent of the past and each partition is observed at its refresh. The densities \(u_t^\varepsilon\) are jointly measurable, have mass one, give absolutely convergent integrals in \eqref{conv} at every \(x\), and satisfy
\begin{equation}\label{density}
 \sup_{0\le t\le T}\|u_t^\varepsilon\|_{L^\infty(\R^d)}\le D .
\end{equation}
The same \(D\) applies throughout the family. The equations are understood as It\^o integral equations with pathwise square integrable amplitudes. In the formal statement, dyadic left-endpoint approximations of the amplitude converge in the time-square norm in probability, and their stochastic sums converge in probability to the displacement. This specifies the stochastic integral in the project. Existence of the coupled solutions with these density bounds is an input.

\paragraph{Responses and potentials.}
The first response is \(g(v)=\exp(-v)\). The second can be \emph{any} nonnegative, globally bounded Lipschitz function on \(\R\). For either response the first class of potentials consists of scalar functions \(K\) bounded below on \(\R^d\), of class \(C^1\) off zero, with \(K,\nabla K\) bounded on \(\{|x|\ge1\}\). For \(0<|x|\le1\) and a constant \(C_K\) require
\begin{equation}\label{env}
 |\nabla K(x)|\le C_K |x|^{1-d},\qquad
 |K(x)|\le C_K
 \begin{cases}
  1+|\log |x||,&d=2,\\
  |x|^{2-d},&d>2.
 \end{cases}
\end{equation}
A value assigned at zero has no effect on \eqref{moll}. There is no radiality or sign condition beyond the lower bound. The second class is the exact unscreened planar logarithm with the following normalization and moment assumption,
\begin{equation}\label{planar}
 d=2,\qquad K(x)=-\frac{\chi}{2\pi}\log|x|\quad (x\ne0),\qquad
 \int_{\R^2}|y|^m u_0(y)\dd y<\infty\quad (m=1,2,\ldots).
\end{equation}
Here \(0<\chi\le4\pi\) for the exponential response and any fixed \(\chi>0\) for a bounded Lipschitz response. The moments in \eqref{planar} can grow arbitrarily with their order. Adding a constant to \(K\) shifts both signals by that constant and in particular changes the exponential amplitude. We use \eqref{planar} with its stated additive normalization.

\begin{theorem}[Uniform trajectory estimate]\label{main}
Assume the solution, response and potential hypotheses above. Fix \(0<\rho\le1\) and \(c>0\), and suppose \(p-1\ge cN^\rho\). In dimensions \(d=2,3\) take
\begin{equation}\label{low}
 0<\beta<\rho/2,\qquad 0<\alpha<\rho/2.
\end{equation}
In dimensions \(d\ge4\), take \(0<\beta<\rho/(d-1)\) and then
\begin{equation}\label{high}
 0<\alpha<
 \begin{cases}
  (\rho-(d-4)\beta)/2,&0<\beta\le\rho/d,\\
  \rho-(d-2)\beta,&\rho/d<\beta<\rho/(d-1).
 \end{cases}
\end{equation}
For every \(\gamma>0\) there exist \(C_{\gamma,T}>0\) and \(N_0\) such that for every admissible \(N\ge N_0\), every admissible \(p\), every \(\tau>0\), and every such coupling with density bound \(D\),
\begin{equation}\label{target}
 \Prb\left(\sup_{0\le t\le T}\max_{1\le i\le N}
       |\widetilde X_i(t)-\overline X_i(t)|\ge N^{-\alpha}\right)
 \le C_{\gamma,T}N^{-\gamma}.
\end{equation}
\end{theorem}
Here and below the constants may depend on the fixed response and potential, the mollifier, the initial law, \(d,D,T,c\) and the exponents. The order of quantifiers in \eqref{target} permits \(\tau=\tau_N\) to shrink with \(N\) and also permits \(\tau\ge T\). When \(p=N\), \eqref{rbm} is the all-to-all system. Even then there is a sampling error between an empirical signal and the continuum convolution. When \(p<N\), the same estimate concerns the batch system itself. It does not require coupling the batch system to an intermediate all-to-all process.

\begin{corollary}[Green potentials and bounded Lipschitz potentials]\label{examples}
For either response and each fixed \(\chi>0\), Theorem~\ref{main} applies to the Newtonian potential of strength \(\chi\) in \(d\ge3\) and the screened Newtonian potential of strength \(\chi\) in \(d\ge2\). For the planar unscreened potential the conclusion holds under \eqref{planar}, with the strength ranges specified there. If \(K\) is globally bounded and Lipschitz, the conclusion holds with the exponents \eqref{low} in every \(d\ge2\).
\end{corollary}

The explicit verification of the Green kernels is given in Appendix~\ref{kernelchecks}. A second consequence concerns the law of any fixed collection of tagged particles. For a metric space with distance \(d_*\), write
\begin{equation}\label{BLdef}
 d_{\rm BL}(\mu,\nu)=
 \sup_{\|\phi\|_\infty\le1,\ \operatorname{Lip}_{d_*}(\phi)\le1}
 \left|\int\phi\,\dd\mu-\int\phi\,\dd\nu\right|.
\end{equation}
On \((\R^d)^k\) we use \(d_*(x,y)=\max_{j\le k}|x_j-y_j|\). Write \(\mu_t^\varepsilon(\dd x)=u_t^\varepsilon(x)\dd x\).

\begin{corollary}[Finite marginals at the mollification scale]\label{marginals}
Under Theorem~\ref{main}, let \(i_1,\dots,i_k\) be distinct labels with \(1\le k\le N\). For all admissible \(N,p,\tau\) with \(N\ge N_0\),
\begin{equation}\label{fixedmarg}
 \sup_{0\le t\le T} d_{\rm BL}
 \left(\mathcal L(\widetilde X_{i_1}(t),\ldots,\widetilde X_{i_k}(t)),
              (\mu_t^\varepsilon)^{\otimes k}\right)
 \le N^{-\alpha}+2 C_{\gamma,T}N^{-\gamma}.
\end{equation}
\end{corollary}
The metric convention makes the right side independent of the number of selected labels. For fixed \(k\), weak convergence of \(\mu_t^\varepsilon\) to a specified continuum law then identifies the limiting product. Section~\ref{laws} also gives the analogous comparison for bounded Lipschitz functions of paths.

The argument starts in Section~\ref{ideas} with an estimate for a stopped power mean of the displacements. Section~\ref{convergence} relates that estimate to the maximum over all labels and proves Theorem~\ref{main}. Section~\ref{laws} proves Corollary~\ref{marginals} and distinguishes its reference law from an unregularized limit. The appendices establish the estimates on a single reference sample and the moment bounds needed by the planar logarithm.

\section{A power-mean estimate for the stopped system}\label{ideas}

At a fixed time, the errors of different particles depend on one another through their common batches. The useful quantity is the sum of their moments. For a configuration \(z=(z_1,\ldots,z_N)\) set
\begin{equation}\label{norms}
 \|z\|_{m,N}=\left(\frac1N\sum_{i=1}^N |z_i|^m\right)^{1/m},
 \qquad \|z\|_{\infty,N}=\max_{i\le N}|z_i|.
\end{equation}
We will estimate the first norm after stopping the process when the second norm reaches a prescribed distance. This allows us to use a local increment bound on every interacting pair, including a pair in which only one endpoint has a large displacement.

\subsection{Stopping and the power-mean estimate}
Write \(b=\max\{\alpha,\beta\}\) and \(a=N^{-b}\). The choice \(a\le\varepsilon\) keeps the change of each pair displacement within \(2\varepsilon\). The choice \(a\le N^{-\alpha}\) makes every crossing at the advertised error scale observable at this smaller threshold.

Define the common first crossing, capped at \(T\), by
\begin{equation}\label{stop}
 S=T\wedge\inf\{t\in[0,T]:\max_i|\ee_i(t)|\ge a\},
 \qquad \inf\varnothing=+\infty .
\end{equation}
Continuity ensures that \(\max_i|\ee_i(t\wedge S)|\le a\). If a crossing occurs by \(T\), at least one stopped displacement has norm \(a\) at \(T\). The converse statement with just \(S=T\) would be false because the uncrossed paths also have \(S=T\). We retain the displacement when reading out the probability.

For each even \(m\ge2\) let
\begin{equation}\label{fm}
 F_m(t)=\frac{1}{N}\sum_{i=1}^N \E|\ee_i(t\wedge S)|^m .
\end{equation}

By \eqref{norms}, \(F_m(t)=\E\|\ee(t\wedge S)\|_{m,N}^m\). The gap between the sampling scale and the stopping scale will allow us to turn this expected moment into a probability for all labels. Choose a real number \(\theta>b\) satisfying
\begin{equation}\label{margins}
 2\theta+(d-4)_+\beta<\rho,\qquad
 \theta+(d-2)\beta<\rho,\qquad h_+=\max\{h,0\}.
\end{equation}
In particular \((d-1)\beta<\rho\) by the second inequality and \(\theta>\beta\).

\begin{proposition}[Stopped power mean]\label{powerBound}
Under the assumptions of Theorem~\ref{main}, for every positive even integer \(m\ge2\) and \(H>0\),
\begin{equation}\label{powerest}
 \E\left[\sup_{0\le t\le T}\|\ee(t\wedge S)\|_{m,N}^{m}\right]
     \le C_{m,H,T}\big(N^{-m\theta}+N^{-H}\big).
\end{equation}
The constant is uniform in \(N,p,\tau\) and in couplings satisfying \eqref{density}.
\end{proposition}

The two restrictions on \(\theta\) come from sampling the potential at accuracy \(N^{-\theta}\). If \(B_\varepsilon\) bounds the size of one observation and \(V_\varepsilon\) bounds its variance, Bernstein's estimate uses the smaller of
\[
 (p-1)N^{-2\theta}/V_\varepsilon,\qquad
 (p-1)N^{-\theta}/B_\varepsilon .
\]
Lemma~\ref{signal-moments} bounds \(V_\varepsilon\) and \(B_\varepsilon\) by constants times \(N^{(d-4)_+\beta}\) and \(N^{(d-2)\beta}\), respectively, up to logarithmic factors. Each sampling exponent grows as a positive power of \(N\) when \eqref{margins} holds. For the unbounded planar logarithm, Proposition~\ref{logrows} obtains the same open range by truncating the reference positions. To see which pairs \((\beta,\alpha)\) admit such a \(\theta\), put

\[
 \Theta=\min\{(\rho-(d-4)_+\beta)/2,\ \rho-(d-2)\beta\}.
\]
In dimension two it equals \(\rho/2\). In dimension three the condition \(\beta<\rho/2\) makes the second entry larger than \(\rho/2\). For \(d\ge4\), the two entries agree when \(d\beta=\rho\). Below that value the variance bound is the smaller one. Above it the size of one large observation gives the smaller bound. On the first interval \(\beta\le\rho/d\) implies \(2\beta+(d-4)\beta<\rho\) and \((d-1)\beta<\rho\). On the second interval \(\beta<\Theta\) is precisely \((d-1)\beta<\rho\). These calculations give \eqref{low} and \eqref{high} as successive restrictions on \(\beta\) and \(\alpha\). For any admitted pair the interval \((b,\Theta)\) is open and nonempty. One can, for example, use its midpoint.

In dimension four the variance is logarithmic. With full-size batches \(\rho=1\), the choice \(\beta=1/4\) still permits each \(\alpha<1/2\). If \(\beta=3/10\), the single-observation term changes the admissible range to \(\alpha<2/5\). This loss arises before any estimate on a stochastic trajectory is made. It measures the cost of resolving a stronger peak with the same number of partners. At the other extreme a bounded Lipschitz potential has uniformly bounded samples and a bounded slope at every resolution. Its variance calculation is dimension-independent.

The proof of Proposition~\ref{powerBound} has two parts. We first keep the reference positions and the partition fixed and compare the two amplitudes. We then integrate a moment estimate for the amplitude error over time. In the first part, independent sampling is available for the reference positions. In the second, the stopping time may depend on the complete particle history.

\subsection{The two errors in the diffusion coefficient}

Fix for the moment a deterministic time \(t\). Write \(Y_i=\overline X_i(t)\), \(\widetilde x_i=\widetilde X_i(t)\) and suppress \(t\) in \(Q_i^t\). At the \emph{signal} level the identity
\begin{align}
 Q_iK^\varepsilon(\widetilde x)-v_t^\varepsilon(Y_i)
    &=D_i+R_i, \label{split}\\
 D_i&=Q_iK^\varepsilon(\widetilde x)-Q_iK^\varepsilon(Y),\nonumber\\
 R_i&=Q_iK^\varepsilon(Y)-v_t^\varepsilon(Y_i)\nonumber
\end{align}
separates the two tasks. In \(D_i\) the list of partners is held fixed and both endpoints of each pair have moved. In \(R_i\) every position is a reference position and randomness comes exclusively from sampling the reference law. Given the partition and \(Y_i=x\), the \(p-1\) observations \(K^\varepsilon(x-Y_a)\), \(a\in B_t(i)\setminus\{i\}\), are independent with expectation \(v_t^\varepsilon(x)\). One can equivalently prove this by integrating over \(x\) and over every possible partition. The conditioning uses no information about the error having stayed small up to \(t\).

The amplitude difference, which actually multiplies the noise, is
\begin{equation}\label{da}
 \delta A_i(t)=A\big(Q_iK^\varepsilon(\widetilde x)\big)
                   -A\big(v_t^\varepsilon(Y_i)\big),\qquad
 \ee_i(t)=\int_0^t\delta A_i(r)\dd W_i(r).
\end{equation}
For a bounded Lipschitz response, rationalizing the square roots yields
\begin{equation}\label{arational}
 |A(v)-A(v')|
   =\frac{2|g(v)-g(v')|}{A(v)+A(v')}
   \le \frac{\Lip(g)}{\sqrt{2}}|v-v'|.
\end{equation}
For the exponential response the derivative satisfies
\begin{equation}\label{aderiv}
 |A'(v)|=\frac{e^{-v}}{\sqrt{2+2e^{-v}}}
           \le 2^{-1/2}e^{-v/2}.
\end{equation}
When \(K\) has a lower bound, every average of \(K^\varepsilon\) has the same lower bound, so \eqref{aderiv} gives a common Lipschitz constant on all signal values that can occur. For the planar logarithm, the derivative factor depends on the position of the tagged particle. It must multiply both terms in \eqref{split}. Keeping it only on the displacement term would underestimate the sampling error in the tails of the reference cloud.

Suppose pair displacements stay within \(2\varepsilon\). A nonnegative even function \(L_\varepsilon\) can be chosen so that
\begin{equation}\label{sloperow}
 |D_i|\le \frac{1}{p-1}\sum_{a\in B_t(i)\setminus\{i\}}
 L_\varepsilon(Y_i-Y_a)\big(|\ee_i(t)|+|\ee_a(t)|\big).
\end{equation}
Its largest value can grow as \(\varepsilon^{1-d}\), but its average against a bounded density has order one. The term multiplying \(|\ee_i|\) is thus a sample average of slopes. The term containing \(|\ee_a|\) is more delicate because the error of a partner can depend on the very positions used in the average. Pulling out a maximum at this stage and then taking expectations would discard useful information on labels. We instead take a moment and sum over all labels. Symmetry of the peer relation turns the bound on outgoing slopes into the bound on incoming slopes that this summation requires.

Here are the reference estimates we use. Write \(s=\chi/(4\pi)\) and \(w(x)=(1+|x|^2)^{1/2}\) in the planar case. For a bounded-below potential take \(L_\varepsilon(z)=C(1+(|z|\vee\varepsilon)^{1-d})\). For the exact planar logarithm take \(L_\varepsilon(z)=C_\chi/(|z|\vee\varepsilon)\) and write
\[
 J_\varepsilon(x,y)=\frac{w(x)+w(y)}{|x-y|\vee\varepsilon}.
\]
The increment bounds for these choices are proved in Lemma~\ref{inc}. At each deterministic time, outside an event of probability at most \(C_HN^{-H}\), the two tests for a bounded-below potential are
\[
 Q_i^t L_\varepsilon(Y)\le C_0,\qquad |R_i|\le N^{-\theta}
 \qquad (1\le i\le N).
\]
For the planar logarithm the tests are
\begin{align*}
 \frac1{p-1}\sum_{a\in B_t(i)\setminus\{i\}}\log w(Y_a)&\le C_0,\\
 \frac1{p-1}\sum_{a\in B_t(i)\setminus\{i\}}J_\varepsilon(Y_i,Y_a)&\le C_0,
 \qquad w(Y_i)|R_i|\le N^{-\theta}.
\end{align*}
The first planar test controls how negative the empirical signal can be. The other two absorb the resulting weight on the slope and the sampling error. Propositions~\ref{basicrows} and \ref{logrows} in Appendix~\ref{lln} give these assertions simultaneously for all rows at the specified time. Lemma~\ref{planmom} in Appendix~\ref{momentproof} supplies all reference moments invoked in the planar estimates.

We now return to both systems at a fixed time \(t\). On \(\{t\le S\}\) the error of either endpoint of a pair is at most \(a\). Hence for each active pair its change in displacement obeys
\[
 |(\widetilde X_i-\widetilde X_j)-(Y_i-Y_j)|
       \le|\ee_i(t)|+|\ee_j(t)|\le2a\le2\varepsilon .
\]
This bound is deterministic on the stopped interval. All reference events below are still defined on the unrestricted probability space.

\begin{lemma}[Transfer between labels]\label{transfer}
Suppose \(a_{ij}\ge0\), \(a_{ij}=a_{ji}\), and \(\sum_j a_{ij}\le C_0\) for each row. For any \(m\ge1\) and \(h_j\ge0\),
\begin{equation}\label{amatrix}
 \frac1N\sum_{i=1}^N\left(\sum_{j=1}^N a_{ij}h_j\right)^m
       \le C_0^m\,\frac1N\sum_{j=1}^N h_j^m .
\end{equation}
\end{lemma}
\begin{proof}
For a row with sum \(q_i>0\), divide by \(q_i\) to obtain probability weights and apply convexity. Its contribution is bounded by \(q_i^{m-1}\sum_j a_{ij}h_j^m\). A zero row contributes zero. Sum over \(i\) and note that \(\sum_i a_{ij}=\sum_i a_{ji}\le C_0\). This rearrangement is precisely where a bound on a typical outgoing row is converted into a bound for the propagation of an arbitrary family of partner errors.
\end{proof}

\begin{lemma}[Amplitude error for bounded-below potentials]\label{basicA}
On the event \eqref{goodbasic}, for each \(m\ge2\) and \(t\le S\),
\begin{equation}\label{AmpControl}
 \frac1N\sum_{i=1}^N|\delta A_i(t)|^m
 \le C_m\left(\frac1N\sum_{i=1}^N|\ee_i(t)|^m+N^{-m\theta}\right).
\end{equation}
On the entire probability space \(|\delta A_i(t)|\le C\) for either allowed response.
\end{lemma}
\begin{proof}
Let \(a_{ij}=L_\varepsilon(Y_i-Y_j)/(p-1)\) for distinct partners and put \(a_{ij}=0\) otherwise. Lemma~\ref{inc} and \eqref{split} give on the event in the statement
\begin{equation}\label{tworow}
 |D_i+R_i|
 \le |\ee_i(t)|\sum_j a_{ij}+\sum_j a_{ij}|\ee_j(t)|+N^{-\theta}.
\end{equation}
For the tagged term use \(\sum_j a_{ij}\le C_0\) directly. For the partner term use Lemma~\ref{transfer}. The final term contributes \(N^{-m\theta}\) after taking the power and averaging. Combining the three estimates uses \((h_1+h_2+h_3)^m\le3^{m-1}\sum h_j^m\) for nonnegative numbers. For bounded Lipschitz \(g\), \eqref{arational} transfers the signal bound to \(\delta A_i\). For \(g(v)=e^{-v}\) all signals lie in the same half-line \(v\ge\inf K\), and \eqref{aderiv} gives the required Lipschitz bound there. The amplitudes are bounded on that half-line for the exponential response and on \(\R\) for a bounded response, including when a reference row fails.
\end{proof}

\begin{lemma}[Amplitude error for the planar logarithm]\label{planarA}
Under \eqref{planar} with the respective strength assumptions, \eqref{AmpControl} holds at \(t\le S\) when the three reference row conditions \eqref{goodlog1}--\eqref{goodlog3} hold. For each even \(m\ge2\) and \(H>0\), the expectation of the stopped average \(m\)-th amplitude-error moment on the complementary event is bounded by \(C_{m,H}N^{-H}\), using a sufficiently large exponent for the row failure probability.
\end{lemma}
\begin{proof}
Consider first \(g(v)=e^{-v}\), \(s\le1\). With \(t\le S\), write \(x_i=\widetilde X_i(t)\). Since \(|x_i-Y_i|\le1\), for \(|z|\le1\) we have
\[
 |x_i-x_j-\varepsilon z|\le C w(Y_i)w(Y_j).
\]
The logarithm of this bound is integrable against \(j\). Inserting it in \eqref{moll}, then averaging over the partners, gives
\begin{align*}
 Q_iK^\varepsilon(\widetilde X(t))
 \ge -C_s-2s\log w(Y_i)
       -\frac{2s}{p-1}\sum_{a\in B_t(i)\setminus\{i\}}\log w(Y_a).
\end{align*}
By \eqref{goodlog1} this is at least \(-C_{s,T}-2s\log w(Y_i)\). The reference signal \(v_t^\varepsilon(Y_i)\) satisfies the same bound, using \eqref{refmom} for the last integral. Every number between the two signals inherits that lower bound. By \eqref{aderiv} the Lipschitz factor on this interval is bounded by \(C_{s,T}w(Y_i)^s\le C_{s,T}w(Y_i)\). The mean-value theorem and \eqref{split} now yield
\[
 |\delta A_i|\le C_{s,T}w(Y_i)|D_i|
                       + C_{s,T}w(Y_i)|R_i|.
\]
For the last term use \eqref{goodlog3}. In the first term, the product of \(w(Y_i)\) with the local slope is at most \(C_s J_\varepsilon(Y_i,Y_j)\) by Lemma~\ref{inc}. Define \(a_{ij}=J_\varepsilon(Y_i,Y_j)/(p-1)\) for distinct partners and zero otherwise. The matrix is symmetric, and \eqref{goodlog2} bounds its row sums. Repeating the tagged and partner estimates of \eqref{tworow} proves \eqref{AmpControl}. The presence of \(w(Y_j)\) in \(J_\varepsilon\) permits the reversal of labels in \eqref{amatrix}.

On a failed row event the exponential amplitude can be large. Put \(M_t=\max_j w(Y_j)\). Before \(S\) all mollified pair lengths are bounded by \(C M_t\), by the triangle inequality, so the batch signal is at least \(-2s\log(CM_t)\). From \eqref{jensen} and the common second moment the reference amplitude is bounded by \(C_T w(Y_i)\). Both amplitudes are therefore at most \(C_T(1+M_t)\), whether a row succeeds or fails. The inequality \(M_t^{2m}\le\sum_j w(Y_j)^{2m}\) and Lemma~\ref{planmom} give \(\E(1+M_t)^{2m}\le C_{m,T}N\). For a failure event of probability \(C_{H'}N^{-H'}\), Cauchy--Schwarz bounds its contribution by \(C_{m,T,H'}N^{(1-H')/2}\). Take \(H'\ge2H+1\).

For a bounded Lipschitz response, \eqref{arational} provides a uniform Lipschitz constant even when either signal is very negative. Since \(w\ge1\), \eqref{goodlog2} controls the unweighted slope and \eqref{goodlog3} controls \(|R_i|\). Thus the same two row estimates establish \eqref{AmpControl}. The error in the amplitude is globally bounded, so the exceptional contribution is bounded directly by the failure probability. This verifies the conclusion for all fixed \(s>0\) in this branch.
\end{proof}

\subsection{Integration over the stopped interval}

For deterministic \(r\), take the appropriate success event \(\G_r\) from Proposition~\ref{basicrows} or Proposition~\ref{logrows}. It is measurable because it is defined by finitely many inequalities involving the reference positions, the observed partition and the measurable mean signal. Along a trajectory these quantities are measurable in time. Lemmas~\ref{basicA} and \ref{planarA} imply, for every even \(m\ge2\) and every \(H>0\),
\begin{align}
 &\frac1N\sum_{i=1}^N \E\left[\one_{\{r\le S\}}|\delta A_i(r)|^m\right]
 \le C_{m,H,T}\big(F_m(r)+N^{-m\theta}+N^{-H}\big). \label{source}
\end{align}
Indeed, on \(\G_r\cap\{r\le S\}\) use \eqref{AmpControl} and replace \(\one_{\{r\le S\}}|\ee_i(r)|^m\) by its upper bound \(|\ee_i(r\wedge S)|^m\). On \(\G_r^c\cap\{r\le S\}\), use the exceptional contribution in Lemma~\ref{planarA}, or simply the uniform amplitude bound of Lemma~\ref{basicA}. This proves \eqref{source} without conditioning the reference sample on the stopping time. Its right side is finite, since \(F_m(r)\le a^m\) by continuity.

\begin{lemma}[Stopped moment inequality]\label{mart}
Under the preceding bounds the stopped displacements satisfy
\begin{equation}\label{timemoment}
 F_m(t)\le C_{d,m,T}\int_0^t
      \frac1N\sum_{i=1}^N\E\left[\one_{\{r\le S\}}
                      |\delta A_i(r)|^m\right]\dd r
 \qquad(0\le t\le T).
\end{equation}
\end{lemma}
\begin{proof}
Subtraction in \eqref{da} uses the same Brownian motion in both equations. Stopping the resulting stochastic integral gives
\[
 \ee_i(t\wedge S)=\int_0^t H_i(r)\dd W_i(r),
 \qquad H_i(r)=\one_{\{r\le S\}}\delta A_i(r).
\]
The bounded stopping time follows from continuity and adaptedness of the displacements, using the usual completion of the filtration if necessary. Values at a single refresh or at the integration endpoint have no effect on a time-square integral. The martingale moment inequality applied coordinate by coordinate gives
\[
 \E|\ee_i(t\wedge S)|^m
 \le C_{d,m}\E\left(\int_0^t H_i(r)^2\dd r\right)^{m/2}.
\]
It suffices first to stop when the accumulated squared amplitude reaches a finite level and then pass to the limit by Fatou's lemma. The right side is finite since H\"older's inequality in time gives
\[
 \left(\int_0^t H_i(r)^2\dd r\right)^{m/2}
 \le t^{m/2-1}\int_0^t |H_i(r)|^m\dd r
\]
for \(t>0\), and \eqref{source} bounds the expected integral. Summing over labels proves \eqref{timemoment}. The value at \(t=0\) follows from the common initial conditions.
\end{proof}

The same estimate holds with \(\E|\ee_i(t\wedge S)|^m\) replaced in its proof by \(\E\sup_{v\le t}|\ee_i(v\wedge S)|^m\). Indeed the maximal Burkholder--Davis--Gundy inequality \cite{BDG} bounds this supremum by the same moment of the quadratic variation. Localization followed by Fatou's lemma is justified by \eqref{source} and H\"older's time bound. Summing over \(i\) gives
\begin{equation}\label{stronger-stopped}
 \E\sup_{v\le t}\|\ee(v\wedge S)\|_{m,N}^m
 \le C_{d,m,T}\int_0^t \frac1N\sum_i
              \E[\one_{\{r\le S\}}|\delta A_i(r)|^m]\dd r .
\end{equation}
In taking this sum we used that the supremum of a sum of nonnegative terms is at most the sum of their suprema.

\begin{proof}[Proof of Proposition~\ref{powerBound}]

Insert \eqref{source} into \eqref{timemoment}. Since \(t\le T\), this gives constants \(C_1,C_2\), independent of \(N,p,\tau\), such that
\[
 F_m(t)\le C_1\int_0^t F_m(r)\dd r
            +C_2(N^{-m\theta}+N^{-H}).
\]
Indeed, for \(f(t)=\int_0^t F_m(r)\dd r\) the last inequality bounds \(f'\) almost everywhere by \(C_1 f+C_2(N^{-m\theta}+N^{-H})\), with \(f(0)=0\). Integration yields
\begin{equation}\label{finalmoment}
 \sup_{0\le t\le T}F_m(t)\le C_{m,H,T}(N^{-m\theta}+N^{-H}).
\end{equation}
The coefficient of \(F_m\) has order one in \(N\) because it came from the sample averages of slopes. Replacing these by the supremum of \(L_\varepsilon\) would make this step depend on an exponentially large function of a power of \(N\).

Inserting \eqref{finalmoment} in \eqref{source} and integrating the right side of \eqref{stronger-stopped} over \([0,T]\) gives \eqref{powerest}. At every deterministic \(r\), the failed reference configurations have been estimated inside this integral. We have taken no union over time, so the proof also covers a number of refreshes that tends to infinity arbitrarily quickly with \(N\).
\end{proof}

For the second moment the first step of this proof is an identity,
\begin{equation}\label{isometry}
 F_2(t)=\frac{d}{N}\sum_i\int_0^t
       \E[\one_{\{r\le S\}}|\delta A_i(r)|^2]\dd r .
\end{equation}
In particular two contributions of opposite sign to the amplitude on successive intervals both increase the time integral in \eqref{isometry}. For higher moments the constant in \eqref{timemoment} can depend on \(m\), since \(m\) will be chosen before taking \(N\) large.

A comparison with scalar It\^o isometry explains how refreshing enters the variance. Suppose an amplitude on each refresh interval is a fresh independent sign times a number \(h\) and that each sign is observed at the interval's start. Then
\[
 \E\left|\int_0^T H_r\dd W(r)\right|^2
       =\E\int_0^T |H_r|^2\dd r=h^2 T .
\]
An ordinary time integral with the same signs would have variance \(h^2\sum_k\ell_k^2\), where \(\ell_k\) are the interval lengths. In the diffusion estimate, rapid refreshing has no such factor in the quadratic variation. This calculation explains the uniform-in-\(\tau\) form of the proof. It makes no optimality claim about the full model.

\section{From the power mean to the maximum}\label{convergence}

Averaging over the labels makes it possible to transfer the error of one partner to another in \eqref{amatrix}. The quantity observed in Theorem~\ref{main} is nevertheless the error of the worst label. There is a cost for recovering a single exceptional particle from an average. We record it explicitly, since the order of the moment and the strict inequalities on the exponents are both needed at this step.

\begin{lemma}[Comparison of crossing events]\label{comparison}
Let \(z_1,\ldots,z_N:[0,T]\to\R^d\) be continuous, and \(1\le m<\infty\). Write \(U_m=\sup_{t\le T}\|z(t)\|_{m,N}\) and \(U_\infty=\sup_{t\le T}\|z(t)\|_{\infty,N}\), where the suprema are taken over \([0,T]\). For each \(h>0\),
\begin{equation}\label{sandwich}
 \{U_m\ge h\}\subseteq\{U_\infty\ge h\}
             \subseteq\{U_m\ge N^{-1/m}h\}.
\end{equation}
If \(z_i(0)=0\), use the first crossing of \(h\) by the maximum, capped at \(T\), and denote it by \(S_h\). Then
\begin{equation}\label{singlehit}
 \one_{\{U_\infty\ge h\}}
       \le Nh^{-m}\|z(T\wedge S_h)\|_{m,N}^m .
\end{equation}
\end{lemma}
\begin{proof}
For each \(t\), the average of the \(m\)-th powers is bounded by the largest such power and is at least \(N^{-1}\) times that largest power. Taking roots and then suprema proves \eqref{sandwich}. On a path where the maximum reaches \(h\), a first crossing exists by continuity on the compact time interval. At least one coordinate of \(z(S_h)\) has length \(h\). Its single summand in the normalized \(m\)-th power at \(T\wedge S_h\) is \(h^m/N\), which proves \eqref{singlehit}. On a path without a hit the left side vanishes. This includes the convention that \(S_h=T\) on uncrossed paths.
\end{proof}

The loss \(N^{-1/m}\) in \eqref{sandwich} is attained when exactly one displacement is nonzero. Its relevance to a probability estimate depends on which rates are asserted. For example, suppose a family of paths has, for every fixed even \(m\) and every \(0<\delta<\delta_*\), a bound
\[
 \Prb(U_m\ge N^{-\delta})\le C_{m,\delta,\gamma}N^{-\gamma}
 \qquad(\gamma>0).
\]
To obtain the corresponding maximum estimate at an exponent \(\alpha<\delta_*\), first choose \(\alpha<\delta<\delta_*\), then choose \(m\) so large that \(1/m<\delta-\alpha\). For \(N\ge1\),
\[
 \{U_\infty\ge N^{-\alpha}\}
 \subseteq\{U_m\ge N^{-\alpha-1/m}\}
 \subseteq\{U_m\ge N^{-\delta}\}.
\]
Thus estimates throughout an open interval of rates pass from the family of power means to the maximum. The reverse implication follows immediately from the first inclusion in \eqref{sandwich}. This comparison, in the spirit of \cite{BC}, explains the value of high powers. In the present system the moment estimate is localized at a maximum stop, so the shorter route to the theorem uses \eqref{singlehit} directly.

\begin{proof}[Proof of Theorem~\ref{main}]
Take \(a=N^{-b}\), \(S\) from \eqref{stop}, and \(b<\theta\) from \eqref{margins}. Put \(E_a=\{\sup_{t\le T}\|\ee(t)\|_{\infty,N}\ge a\}\). Apply \eqref{singlehit} to \(z_i=\ee_i\). The expected terminal power mean is \(F_m(T)\), so \eqref{finalmoment} in the proof of Proposition~\ref{powerBound} gives
\begin{align}
 \Prb(E_a)&\le N^{1+mb} F_m(T)\nonumber\\
 &\le C_{m,H,T}\big(N^{1-m(\theta-b)}+N^{1+mb-H}\big).\label{hitbound}
\end{align}

Choose an even integer \(m>(1+\gamma)/(\theta-b)\) with \(m\ge2\). With this \(m\) fixed, choose \(H>1+mb+\gamma\). In the planar case choose the exponent \(H'\) and the position moment orders for the row estimates afterwards. All of these choices precede \(N,p,\tau\) and the particular coupling. Both powers on the right of \eqref{hitbound} are at most \(-\gamma\). Since \(a=N^{-b}\le N^{-\alpha}\), a crossing of the requested threshold implies \(E_a\). This proves \eqref{target}.
\end{proof}

\begin{proof}[Bounded Lipschitz case of Corollary~\ref{examples}]
For any globally bounded Lipschitz \(K\), its mollification has the same uniform bounds on its size and its Lipschitz constant for every \(\varepsilon\). In \eqref{sloperow} take \(L_\varepsilon=\Lip(K)\). The row sum of slopes is then bounded for every cloud and every partition. At deviation \(h=N^{-\theta}\), the two conditional exponents in \eqref{bern} are bounded below by constants times \(N^{\rho-2\theta}\) and \(N^{\rho-\theta}\), respectively, for positive bounds on the observed size and variance. Constant observations satisfy the same concentration conclusion directly. For every choice in \eqref{low}, take \(b<\theta<\rho/2\). The second inequality in \eqref{goodbasic} then holds with the required probability. Since \(K\) is bounded below, the amplitude estimates and the stopped proof apply without modification, for either response. No differentiability of \(K\) is needed for this assertion.
\end{proof}

At \(p=N\), the fixed-time sample used in this proof contains all the other reference particles. At \(\tau\ge T\), each label keeps the same partners throughout the observation interval, apart from a possible refresh at the endpoint. Both cases satisfy the same concentration argument, since the conditional distribution used in Appendix~\ref{lln} involves just the reference positions at the time under consideration. It is the growing number of partners that permits the powers of \(N\) in \eqref{hitbound}.

\section{Marginal laws and the continuum comparison}\label{laws}

The probability in \eqref{target} concerns a specified coupling. Marginals of the particle system are intrinsic and do not involve its joint realization with the reference processes. To pass to them, apply the coupling estimate to a test function and then integrate. This passage retains a useful feature of the trajectory estimate: one event already tests all observation times and all particle labels.

\subsection{Finite marginals and path observables}

\begin{proof}[Proof of Corollary~\ref{marginals}]
Fix distinct labels \(i_1,\ldots,i_k\). At each \(t\), independence of these reference particles and the law in \eqref{ref} give
\begin{equation}\label{productref}
 \mathcal L(\overline X_{i_1}(t),\ldots,\overline X_{i_k}(t))
            =(\mu_t^\varepsilon)^{\otimes k}.
\end{equation}
Let \(\phi:(\R^d)^k\to\R\) have supremum norm at most one and Lipschitz constant at most one for the maximum metric. If the threshold in \eqref{target} is never reached, the change in \(\phi\) when the selected batch positions are replaced by the reference positions is at most \(N^{-\alpha}\) at \emph{every} \(t\). If the threshold is reached, the change is at most two. Under the coupling this gives
\begin{align*}
 \left|\E\phi(\widetilde X_{i_1}(t),\ldots,\widetilde X_{i_k}(t))
       -\int\phi\,\dd(\mu_t^\varepsilon)^{\otimes k}\right|
 &\le N^{-\alpha}+2\Prb(E_{N^{-\alpha}})\\
 &\le N^{-\alpha}+2C_{\gamma,T}N^{-\gamma},
\end{align*}
where \(E_h\) denotes a crossing of \(h\) by any label on \([0,T]\). Neither bound depends on \(\phi\), \(t\) or the labels. Taking the two suprema gives \eqref{fixedmarg}. Choosing \(\gamma>\alpha\) yields an error of order \(N^{-\alpha}\).
\end{proof}

The same proof works for observables of trajectories, including those depending on different times for different labels. Let \(\mathcal C=C([0,T];\R^d)\) with the uniform norm and give \(\mathcal C^k\) the maximum of the component distances. Write \(P_i^\varepsilon=\mathcal L(\overline X_i(\cdot))\). Independence of the reference paths gives, for the distance \eqref{BLdef} on \(\mathcal C^k\),
\begin{equation}\label{pathmarg}
 d_{\rm BL}\left(
   \mathcal L(\widetilde X_{i_1}(\cdot),\ldots,\widetilde X_{i_k}(\cdot)),
   \bigotimes_{j=1}^k P_{i_j}^\varepsilon\right)
 \le N^{-\alpha}+2C_{\gamma,T}N^{-\gamma}.
\end{equation}
Indeed, on a successful trajectory the distance in \(\mathcal C^k\) between the two arguments is at most \(N^{-\alpha}\). On the exceptional trajectories boundedness of the test again suffices. Products of the individual path laws allow for exactly the independence assumed in \eqref{ref}. At a common observation time \eqref{productref} gives the tensor power of a single density.

For a concrete one-particle observable, let \(\phi:\R^d\to[-1,1]\) be 1-Lipschitz and fix \(t\). One may separate the empirical error into two terms,
\begin{align*}
 \frac1N\sum_{i=1}^N\phi(\widetilde X_i(t))-\int\phi\,\dd\mu_t^\varepsilon
 &=\frac1N\sum_{i=1}^N
         \big(\phi(\widetilde X_i(t))-\phi(\overline X_i(t))\big)\\
 &\quad+\frac1N\sum_{i=1}^N
         \left(\phi(\overline X_i(t))-\int\phi\,\dd\mu_t^\varepsilon\right).
\end{align*}
The expected absolute value of the first term is at most the right side of \eqref{fixedmarg} by the same crossing event. The second term is centered, and independence gives variance at most \(1/N\). Thus the expected absolute discrepancy is at most \(N^{-\alpha}+2C_{\gamma,T}N^{-\gamma}+N^{-1/2}\). The reference sampling calculation is at a fixed time. The common constant permits a supremum of these expectations over \(t\), with the time supremum still outside the expectation.

\subsection{A conditional comparison without mollification}

In \eqref{fixedmarg}, \(\mu_t^\varepsilon\) itself depends on \(N\) through \(\varepsilon=N^{-\beta}\). To identify the marginal limit at resolution zero, let \(\mu_t\) be a candidate probability law, for example a solution of \eqref{pde}. Suppose that an independent continuum estimate yields
\begin{equation}\label{continuumbias}
 \sup_{0\le t\le T} d_{\rm BL}(\mu_t^\varepsilon,\mu_t)
     \le r_T(\varepsilon),\qquad \lim_{\varepsilon\downarrow0}r_T(\varepsilon)=0 .
\end{equation}
For a test in \eqref{BLdef} on \((\R^d)^k\), replace the \(k\) factors of \((\mu_t^\varepsilon)^{\otimes k}\) one at a time by \(\mu_t\). In each replacement integration against the other \(k-1\) probability measures leaves a one-variable test bounded by one and 1-Lipschitz. This telescoping argument gives
\[
 d_{\rm BL}\big((\mu_t^\varepsilon)^{\otimes k},\mu_t^{\otimes k}\big)
       \le k\,d_{\rm BL}(\mu_t^\varepsilon,\mu_t).
\]
Consequently the triangle inequality and \eqref{fixedmarg} yield
\begin{align}
 &\sup_{0\le t\le T}
 d_{\rm BL}\left(\mathcal L(\widetilde X_{i_1}(t),\ldots,\widetilde X_{i_k}(t)),
                    \mu_t^{\otimes k}\right)\nonumber\\
 &\hspace{25mm}\le N^{-\alpha}+2C_{\gamma,T}N^{-\gamma}
                                +k\,r_T(N^{-\beta}). \label{conditional-law}
\end{align}
For fixed \(k\) this gives weak propagation of chaos towards the prescribed \(\mu_t\) under \eqref{continuumbias}. Pointwise-in-time convergence of the continuum law is sufficient for the corresponding assertion at one time. The hypothesis \eqref{density} supplies exactly the uniform density bound used in the sampling estimates. Establishing \eqref{continuumbias} for a specified solution requires a separate continuum argument.

The choice of metric matters in this step. Lacker \cite{Lacker} used a hierarchy of relative entropy inequalities to compare the law of a fixed number of particles with a product law. Grass, Guillin and Poquet \cite{GGP} treated nonconstant diffusion matrices that can depend on the empirical measure by controlling the Fisher information in such a hierarchy. For singular attractive drifts, Bresch, Jabin and Wang \cite{BJW} used a modulated free energy to account for the competition between diffusion and attraction.

For the fully interacting planar screened problem, the strong marginal estimates in \cite{BC,BCL,WLH} use additional regularity and entropy arguments. The distance in \eqref{fixedmarg} tests bounded Lipschitz observables. An \(L^1\) estimate for densities would allow bounded tests that vary on arbitrarily small spatial scales, beyond the control given by the Lipschitz step in the proof of Corollary~\ref{marginals}.

\appendix
\section{Reference samples for singular potentials}\label{lln}

This section concerns \(p-1\) observations in a single row of \eqref{row}. We first work with an arbitrary probability density \(u\) bounded by \(D\). All estimates will apply with \(u=u_t^\varepsilon\) without changing the constants. The starting point is an increment bound valid in a neighborhood of a reference displacement. A bound on the derivative at that one displacement alone would give no estimate along the segment joining the two configurations.

\subsection{Local increments and the variance of the signal}

\begin{lemma}[Finite increments]\label{inc}
Suppose \(K\) satisfies \eqref{env} and the exterior bounds of Section~1. For \(0<\varepsilon\le1\) one may take
\begin{equation}\label{leps}
 L_\varepsilon(z)=C\big(1+(|z|\vee\varepsilon)^{1-d}\big)
\end{equation}
in the inequality
\[
 |K^\varepsilon(z+h)-K^\varepsilon(z)|
       \le L_\varepsilon(z)|h|,\qquad |h|\le2\varepsilon.
\]
For the exact planar potential \eqref{planar} one may use \(L_\varepsilon(z)=C_\chi/(|z|\vee\varepsilon)\) on all of \(\R^2\).
\end{lemma}
\begin{proof}
Both \(K\) and its classical gradient on the punctured space are locally integrable. In integration by parts on the complement of a ball of radius \(a\), the absolute value of the boundary contribution for a compactly supported smooth test function is bounded by its supremum times
\[
 C a^{d-1}\sup_{|z|=a}|K(z)|
 \le
 \begin{cases}
 C a(1+|\log a|),&d=2,\\
 C a,&d>2.
 \end{cases}
\]
It follows by taking \(a\downarrow0\) that the distributional first derivative is represented by the locally integrable gradient. In particular \(\nabla K^\varepsilon\) is the mollification of that gradient. This observation avoids the cost of differentiating the mollifier pointwise, which in the planar case would also bring an extraneous logarithm.

For \(|z|\le4\varepsilon\), each point \(w\) on the segment from \(z\) to \(z+h\) has \(|w|\le6\varepsilon\). Boundedness of \(j\) and its support give
\[
 |\nabla K^\varepsilon(w)|\le C+C\varepsilon^{-d}
       \int_{|y|\le7\varepsilon}|y|^{1-d}\dd y
 \le C(1+\varepsilon^{1-d}).
\]
Here the extra constant covers the bounded exterior gradient. For \(|z|>4\varepsilon\), every argument \(y=w-\varepsilon z'\) in the convolution satisfies \(|y|\ge |z|-3\varepsilon\ge |z|/4\). The interior and exterior bounds give \(C(1+|z|^{1-d})\) throughout the segment. Integration along it proves \eqref{leps}. For \eqref{planar}, the ordinary gradient has size \(2s/|y|\) at every \(y\ne0\), with \(s=\chi/(4\pi)\). The same two estimates hold without the additive constant. This decay at large displacement will matter for exponentially growing amplitude derivatives.
\end{proof}

\begin{lemma}[Conditional moment bounds]\label{signal-moments}
Let \(Y\) have density \(u\) and fix \(x\in\R^d\). For the bounded-below potential class, let \(B_\varepsilon\) and \(V_\varepsilon\) be the entries of the following table.
\[
\begin{array}{c|c|c}
 d&B_\varepsilon&V_\varepsilon\\ \hline
 2&1+|\log\varepsilon|&1\\
 3&\varepsilon^{-1}&1\\
 4&\varepsilon^{-2}&1+|\log\varepsilon|\\
 d\ge5&\varepsilon^{2-d}&\varepsilon^{4-d}
\end{array}
\]
The centered observation \(K^\varepsilon(x-Y)-\E K^\varepsilon(x-Y)\) has magnitude at most \(CB_\varepsilon\) and variance at most \(CV_\varepsilon\), uniformly in \(x\). The slope satisfies
\begin{equation}\label{slope-m}
 \E L_\varepsilon(x-Y)\le C,\quad
 \|L_\varepsilon\|_\infty\le C\varepsilon^{1-d},\quad
 \operatorname{Var}L_\varepsilon(x-Y)\le C\varepsilon^{1-d}.
\end{equation}
\end{lemma}
\begin{proof}
In the core \(|z|\le2\varepsilon\) one has the pointwise bounds
\[
 |K^\varepsilon(z)|\le
 \begin{cases}
  C(1+|\log\varepsilon|),&d=2,\\
  C\varepsilon^{2-d},&d>2 .
 \end{cases}
\]
For the power kernel this follows by integrating \(|y|^{2-d}\) on a ball of radius \(3\varepsilon\) and multiplying by \(C\varepsilon^{-d}\). In dimension two, after rescaling, the integral of the absolute logarithm over a ball of fixed radius is finite. Outside the core and inside the unit ball one obtains the same bounds with \(\varepsilon\) replaced by \(|z|\). For \(|z|\ge1\) the bound is constant when \(\varepsilon\le1/4\), by a positive lower bound on the radii of the convolution arguments. For larger \(\varepsilon\) one can use the core estimate up to a fixed radius and the exterior estimate thereafter. These estimates give \(B_\varepsilon\), with at most a factor two for centering.

The second moment of the uncentered observation bounds the variance. In \(d>2\), the core contributes at most \(C D\varepsilon^d\varepsilon^{4-2d}\), and the annulus contributes at most
\begin{equation}\label{annulus}
 C D\int_\varepsilon^1 r^{2(2-d)}r^{d-1}\dd r
        =C D\int_\varepsilon^1 r^{3-d}\dd r .
\end{equation}
The exterior contribution is bounded using unit mass. At \(d=3\) the integral is bounded, at \(d=4\) it gives \(|\log\varepsilon|\), and at higher dimensions it is bounded by a constant times \(\varepsilon^{4-d}\). In dimension two, use \(\int_0^1(1+|\log r|)^2r\dd r<\infty\) and \(\sup_{0<\varepsilon\le1}\varepsilon^2(1+|\log\varepsilon|)^2<\infty\). The estimates use the density bound only where the integrand can be singular.

Finally \(|z|^{1-d}\) has finite integral on the unit ball, since its radial integral is constant times \(\int_0^1\dd r\). This proves the first assertion in \eqref{slope-m}. The supremum follows from \eqref{leps}, and \(L_\varepsilon^2\le\|L_\varepsilon\|_\infty L_\varepsilon\) gives the variance bound. This last estimate is sufficient because the allowed deviation for the slope is of order one.
\end{proof}

\subsection{Concentration for the bounded-below class}

We recall the elementary form of Bernstein's estimate used below, as in \cite[Chapter~2]{BLM}. For independent centered real \(Z_1,\ldots,Z_n\) with \(|Z_k|\le B\), \(\E Z_k^2\le V\), and \(h>0\),
\begin{equation}\label{bern}
 \Prb\left(\left|n^{-1}\sum_{k=1}^nZ_k\right|\ge h\right)
 \le 2\exp\left(-\frac{nh^2}{2(V+Bh/3)}\right).
\end{equation}
Indeed, for \(0<\lambda B<3\) the series for the exponential and \(\E|Z_k|^a\le VB^{a-2}\), \(a\ge2\), give
\[
 \E e^{\lambda Z_k}\le
 \exp\left(\frac{\lambda^2V}{2(1-\lambda B/3)}\right).
\]
Multiply the \(n\) bounds, apply Markov's inequality and take \(\lambda=h/(V+Bh/3)\). Applying the estimate to \(-Z_k\) gives the second tail. Degenerate constant observations are immediate. For positive \(B,V\), the exponent in \eqref{bern} is at least a universal positive constant times \(\min\{nh^2/V,nh/B\}\).

\begin{proposition}[Successful reference rows]\label{basicrows}
Choose \(\theta\) as in Section~\ref{ideas}. For the bounded-below class there is a constant \(C_0\) such that at every deterministic \(t\in[0,T]\), the simultaneous conditions
\begin{equation}\label{goodbasic}
 \max_i Q_i^t L_\varepsilon(Y)\le C_0,\qquad
 \max_i|Q_i^tK^\varepsilon(Y)-v_t^\varepsilon(Y_i)|\le N^{-\theta}
\end{equation}
have failure probability at most \(C_H N^{-H}\) for each \(H>0\). The constants work for all the batch sizes and refresh intervals in Theorem~\ref{main}.
\end{proposition}
\begin{proof}
Condition on the partition at \(t\) and on the position of label \(i\). For a specified value \(x\) of this position, each partner has density \(u_t^\varepsilon\), independently of the others. Formula \eqref{slope-m} bounds the conditional mean of a slope observation by \(C\). Choose \(C_0=C+1\), increasing it if necessary. The probability that the row average exceeds \(C_0\) is at most \(2\exp[-c'(p-1)\varepsilon^{d-1}]\) by \eqref{bern} at deviation one. Because \(\rho-(d-1)\beta>0\), this exponent dominates a positive power of \(N\).

For the second condition take \(h=N^{-\theta}\) and use the two bounds from Lemma~\ref{signal-moments} in \eqref{bern}. There is a \(\delta>0\) depending only on the strict margins in \eqref{margins} such that
\[
 \frac{(p-1)h^2}{V_\varepsilon}\ge c' N^\delta,\qquad
 \frac{(p-1)h}{B_\varepsilon}\ge c' N^\delta
\]
for all sufficiently large \(N\). For instance in \(d=4\) the denominator in the first estimate includes \(1+\beta\log N\), which is absorbed by taking \(\delta<\rho-2\theta\). In \(d=2\) it is the second estimate that may carry the logarithm. All conditional bounds are uniform in \(x\) and in the identities of the partners. Integration over these variables and a union bound over the \(N\) rows give \(C N\exp(-c'N^{\delta'})\) for some \(\delta'>0\). This is at most \(C_HN^{-H}\) for each fixed \(H\).
\end{proof}

Two features of this proposition are worth keeping in mind when using it inside a stochastic equation. Overlapping rows can be strongly dependent, and the proof only uses a union bound between rows. Also, the conditional independence is that of \emph{reference positions} given the tag and partition. Conditional on the entire finite cloud, choosing partners would instead be sampling without replacement from a fixed population. These are different conditional distributions. The first is particularly convenient here because its expectation is the continuum convolution in \eqref{conv}.

\subsection{The unscreened logarithm in the plane}

We now take \(K(z)=-2s\log|z|\), where \(s=\chi/(4\pi)>0\). Write \(w(x)=(1+|x|^2)^{1/2}\). In this subsection we assume that for every integer \(q\ge1\)
\begin{equation}\label{refmom}
 \sup_{0\le t\le T}\int_{\R^2} w(y)^q u_t^\varepsilon(y)\dd y\le C_{q,T}
\end{equation}
uniformly in the family. We will derive this bound from the solution and initial-data hypotheses in Appendix~\ref{momentproof}, without using any of the reference row estimates. Separating this moment calculation lets us formulate the sampling question for an arbitrary density satisfying \eqref{density} and \eqref{refmom}.

\begin{lemma}[Magnitude of the smoothed logarithm]\label{logshape}
For \(0<\varepsilon\le1\) and \(z\in\R^2\),
\begin{equation}\label{logshapeq}
 |K^\varepsilon(z)+2s\log(|z|\vee\varepsilon)|\le C_s .
\end{equation}
In particular
\begin{equation}\label{logamp}
 |K^\varepsilon(x-y)|\le C_s\big(1+|\log\varepsilon|
                      +\log w(x)+\log w(y)\big).
\end{equation}
\end{lemma}
\begin{proof}
If \(|z|\ge2\varepsilon\), the lengths in the mollified integral lie between \(|z|/2\) and \(3|z|/2\). Their logarithms differ from \(\log|z|\) by a bounded amount. If \(|z|\le2\varepsilon\), write \(z=\varepsilon z_0\) in \eqref{moll}. The logarithm splits into \(\log\varepsilon+\log|z_0-z'|\). For \(|z_0|\le2\), the integral of the absolute value of the second term against \(j(z')\dd z'\) is bounded by \(\|j\|_\infty\int_{|y|\le3}|\log|y||\dd y\). Also \(\log((|z|\vee\varepsilon)/\varepsilon)\) is bounded on this region. This proves \eqref{logshapeq}. For \eqref{logamp}, the negative part of \(\log(|x-y|\vee\varepsilon)\) is bounded by \(|\log\varepsilon|\), and its positive part by \(\log(2w(x)w(y))\).
\end{proof}

The derivative factor in \eqref{aderiv} can grow when the tag is far from the cloud. The following two-variable quantity measures how much of that growth is offset by the spatial decay of the slope:
\begin{equation}\label{weighted}
 J_\varepsilon(x,y)=\frac{w(x)+w(y)}{|x-y|\vee\varepsilon}.
\end{equation}
The full first power of \(w\) works up to the endpoint \(s=1\). This choice also makes the coefficient symmetric in \(x,y\), as needed when transferring partner displacements between rows.

\begin{lemma}[Uniform conditional weighted slope]\label{weightedmean}
For any reference law satisfying \eqref{density} and \eqref{refmom},
\[
 \sup_{x\in\R^2}\int_{\R^2}J_\varepsilon(x,y)u_t^\varepsilon(y)\dd y\le C_T .
\]
The bound uses only \(D\), unit mass and the third moment in \eqref{refmom}.
\end{lemma}
\begin{proof}
Since \(w\) is 1-Lipschitz, \(w(x)\le |x-y|+w(y)\). Except on the diagonal, the integrand in \eqref{weighted} is therefore bounded by \(1+2w(y)/|x-y|\). Young's product inequality with powers \(3\) and \(3/2\) gives the upper bound
\[
 1+Cw(y)^3+C|x-y|^{-3/2}.
\]
The last term has conditional integral at most
\[
 D\int_{|z|<1}|z|^{-3/2}\dd z+1
     =2\pi D\int_0^1 r^{-1/2}\dd r+1.
\]
Together with the third moment this gives a constant independent of the tag \(x\) and of \(\varepsilon\).
\end{proof}
This estimate exhibits the endpoint mechanism. For a tag at distance \(R\) from a bounded set of partners the slope is of order \(R^{-1}\). If the weight required by the amplitude is \(R^s\), their product is of order \(R^{s-1}\). At \(s=1\) this remains bounded. For \(s>1\) take any fixed ball of positive reference probability and let the tag go to infinity. The integral of \(w(x)^s/(|x-y|\vee\varepsilon)\) over that ball grows at least as \(cR^{s-1}\). A uniform-in-the-tag bound of this particular form then fails. This computation identifies a limit of the weighted proof, without establishing necessity of the strength condition for particle convergence.

\begin{proposition}[Planar reference rows]\label{logrows}
Suppose \eqref{density} and \eqref{refmom} hold in \(d=2\), with \(0<\beta<\rho/2\) and \(b<\theta<\rho/2\). For any fixed \(s>0\), there is a constant \(C_0\) such that at each deterministic \(t\), except on a set of probability at most \(C_H N^{-H}\), all rows satisfy
\begin{align}
 \frac1{p-1}\sum_{a\in B_t(i)\setminus\{i\}}\log w(Y_a)&\le C_0,\label{goodlog1}\\
 \frac1{p-1}\sum_{a\in B_t(i)\setminus\{i\}}J_\varepsilon(Y_i,Y_a)&\le C_0,\label{goodlog2}\\
 w(Y_i)|Q_i^t K^\varepsilon(Y)-v_t^\varepsilon(Y_i)|&\le N^{-\theta}.\label{goodlog3}
\end{align}
Here \(H>0\) is arbitrary. All constants are uniform in \(t,p,\tau\) in the stated ranges.
\end{proposition}
\begin{proof}
Choose \(\lambda>0\) small enough that
\begin{equation}\label{lambda}
 \lambda+\beta<\rho,\qquad 2\lambda+2\theta<\rho ,
\end{equation}
and put \(M=N^\lambda\). For any integer \(q\ge1\), Markov's inequality and a union bound give
\begin{equation}\label{tailM}
 \Prb\big(\exists i:|Y_i|>M\big)\le C_{q,T}N M^{-q}.
\end{equation}
By changing \(q\), this probability is of arbitrarily high algebraic order. We use \eqref{tailM} only to recover the original observations from truncated ones. In the concentration estimate itself, fix the partition and a tag \(Y_i=x\) with \(|x|\le M\), and multiply each partner observation by its own indicator \(\one_{\{|Y_a|\le M\}}\). Conditional independence is then immediate.

For the first row the truncated variable is nonnegative, bounded by \(C\log(eN)\), and its mean is bounded by \eqref{refmom}. At deviation one, \eqref{bern} gives an exponent at least \(c'(p-1)/\log(eN)\), using variance bounded by its maximum times its mean. For the second row, the maximum of the truncated observation is \(C N^{\lambda+\beta}\) and its mean is uniformly bounded by Lemma~\ref{weightedmean}. The same argument gives exponent \(c'(p-1)N^{-\lambda-\beta}\). On the event in which every position lies within the truncation radius, both upper bounds apply to the untruncated row itself. We need no estimate on the difference of the means for these two one-sided upper tests.

For the last row define \(Z=w(x)K^\varepsilon(x-Y)\one_{\{|Y|\le M\}}\). Equation~\eqref{logamp} gives \(|Z|\le C N^\lambda\log(eN)\). To replace its conditional expectation by \(w(x)v_t^\varepsilon(x)\), estimate the removed tail, uniformly for \(|x|\le M\), by
\[
 C N^\lambda\int_{|y|>M}
          (1+\log(eN)+\log w(y))u_t^\varepsilon(y)\dd y .
\]
For each integer \(q\) this is at most \(C_{q,T} N^\lambda(1+\log(eN))M^{-q}\), by the moments of orders \(q\) and \(q+1\). Choose \(q\) large enough for it to be at most \(N^{-\theta}/2\) for large \(N\). This centering step is necessary because \(R_i\) is centered at the \emph{full} continuum mean. Apply \eqref{bern} at deviation \(N^{-\theta}/2\) with variance bounded by the square of the maximum of \(Z\). The exponent is bounded below by
\[
 c'\,\frac{N^{\rho-2\lambda-2\theta}}{\log^2(eN)}.
\]
All three exponents dominate a positive power by \eqref{lambda}. Integrate the conditional estimates for \(|x|\le M\), sum over labels, and add \eqref{tailM}, increasing \(q\) for the desired \(H\). On the complement of the resulting failure set all truncated averages coincide with the observed averages. The bias bound gives \eqref{goodlog3}, and the first two estimates give \eqref{goodlog1}--\eqref{goodlog2}.
\end{proof}

There is a useful distinction between the last two propositions. In Proposition~\ref{basicrows}, boundedness at large distances makes the variance estimate uniform even when \(u_0\) has no moments. In Proposition~\ref{logrows}, large distances enter the observed value of the signal itself. Control of a single third moment suffices for the mean weighted slope. The removal of a truncation whose failure is smaller than \(N^{-H}\) for \emph{every} \(H\) is where the proof uses the whole sequence of moments. No estimate uniformly bounded as \(q\to\infty\) has been taken.

\subsection{The Green potentials}\label{kernelchecks}

\begin{proof}[Verification for the Green potentials]
In dimension \(d>2\) the Newtonian kernel with \(-\Delta G=\delta_0\) is
\[
 G(x)=\frac{\Gamma(d/2-1)}{4\pi^{d/2}}|x|^{2-d}.
\]
It is nonnegative, bounded outside the unit ball and its gradient has size \(C_d |x|^{1-d}\). For \(I-\Delta\) use the positive Bessel kernel of order two \cite{AS} in its heat integral form
\[
 G(x)=\int_0^\infty e^{-r}(4\pi r)^{-d/2}
                  \exp\big(-|x|^2/(4r)\big)\dd r .
\]
On \(0<r<1\), putting \(z=|x|^2/(4r)\) bounds this part by a constant times
\[
 |x|^{2-d}\int_{|x|^2/4}^\infty z^{d/2-2}e^{-z}\dd z .
\]
For \(d>2\) the integral is bounded at its lower limit. For \(d=2\) the integral of \(z^{-1}\) up to one gives \(C(1+|\log|x||)\). After differentiating with respect to \(x\), the integral on \(r<1\) is bounded by \(C|x|^{1-d}\int_{|x|^2/4}^\infty z^{d/2-1}e^{-z}\dd z\). Differentiation off zero is justified by the exponential at small \(r\). On \(r\ge1\), use \(|x|r^{-1}e^{-|x|^2/(4r)}\le C r^{-1/2}\) and the factor \(e^{-r}\). These bounds also control both quantities for \(|x|\ge1\). Multiplying by \(\chi>0\) preserves the hypotheses. In \(d=2\) the unscreened Green function is exactly \eqref{planar} at strength \(\chi\). Section~\ref{convergence} proves the assertion for bounded Lipschitz potentials.
\end{proof}

\section{Position moments for the planar logarithm}\label{momentproof}

We prove the bound \eqref{refmom} for the planar logarithm. This step concerns just one reference particle. The law in \eqref{ref} is deterministic and is the same law as the one appearing in the signal \eqref{conv}. Consequently a moment estimate for the particle also controls the moments that enter the signal bound.

\begin{lemma}[Reference moments in the plane]\label{planmom}
Under \eqref{planar} and the solution hypotheses, \eqref{refmom} holds for \(g(v)=e^{-v}\) if \(0<s\le1\), and for any nonnegative bounded Lipschitz \(g\) if \(s>0\). Its constants are independent of \(N,p,\tau\) and of the choice of coupled solution.
\end{lemma}
\begin{proof}
For even \(m\ge2\) take \(f_m(x)=w(x)^m\). Direct differentiation gives
\begin{align}
 \Delta f_m(x)
  &=md\,w(x)^{m-2}+m(m-2)|x|^2w(x)^{m-4}
       \le C_{d,m}w(x)^{m-2}. \label{laptest}
\end{align}
Consider a single reference trajectory \(Y(t)=\overline X_i(t)\) with amplitude \(A(v_t^\varepsilon(Y(t)))\). If \(g\) is bounded, this amplitude is uniformly bounded. Stop the process when \(|Y(t)|\) first reaches a radius \(R\), taking the stopping time to be zero for paths starting outside the ball. It\^o's formula has expected drift bounded by a constant times \(\E f_m(Y(t\wedge S_R))\) by \eqref{laptest}. Gr\"onwall's inequality gives a bound independent of \(R\). Fatou's lemma as \(R\uparrow\infty\) gives the asserted even moments. Since \(w\ge1\), bounds for intermediate powers follow. In this part of the proof \(s\) has played no role.

For the exponential response, a direct estimate in terms of the second moment is natural. To justify its use we first show that moments are indeed finite for each fixed system, before deriving a bound uniform in systems. Define the deterministic function
\[
 l(t)=\int_{\R^2}\log w(y)u_t^\varepsilon(y)\dd y .
\]
For fixed \(\varepsilon>0\), \eqref{logshapeq} and the growth at infinity show that \(K^\varepsilon(-y)+2s\log w(y)\) is bounded in \(y\). Absolute integrability in \eqref{conv} at \(x=0\) gives finite \(l(t)\). More generally, on every fixed ball \(|x|\le R\) one has
\begin{equation}\label{clocklocal}
 \big|v_t^\varepsilon(x)+2s l(t)\big|\le C_{R,\varepsilon,s}.
\end{equation}
Indeed, for \(|y|>2R+2\), the ratio \((|x-y|\vee\varepsilon)/w(y)\) is bounded above and below by positive constants. For the remaining \(y\), \(|x-y|\vee\varepsilon\) is between \(\varepsilon\) and \(3R+2\). Equation~\eqref{logshapeq} proves the assertion after integration.

The time integral of \(A(v_t^\varepsilon(Y(t)))^2\) is finite on almost every trajectory by the solution assumption. A continuous trajectory on \([0,T]\) is bounded. Select one trajectory with both properties and enclose it in a ball of finite radius. By the upper bound on \(v_t^\varepsilon\) in \eqref{clocklocal},
\begin{equation}\label{clock}
 \int_0^T \exp(2s l(t))\dd t<\infty .
\end{equation}
The integrand is deterministic, so this conclusion holds for the fixed system. The numerical size of \eqref{clock} need not yet be uniform. For arbitrary \(x\), \(|x-y-\varepsilon z|\le 3w(x)w(y)\) on the support of \(j\). Taking logarithms in the formula for \(v_t^\varepsilon\) gives
\[
 A(v_t^\varepsilon(x))^2
     \le 2+C_s w(x)^{2s}\exp(2s l(t))
     \le C_s w(x)^2(1+\exp(2s l(t))).
\]
Here \(s\le1\) is used for the last inequality. Apply It\^o's formula to \(f_m(Y(t\wedge S_R))\) and use \eqref{laptest}. The expected drift is bounded by the stopped expected moment times the integrable time factor in the last display. Localization on each ball makes the martingale term integrable by \eqref{clock}. Gr\"onwall and Fatou now give all moments finite uniformly on \([0,T]\) for this fixed \(\varepsilon\) and this solution.

We next eliminate the system dependence. Write \(M_2(t)=\int|y|^2u_t^\varepsilon(y)\dd y\). Jensen's inequality for the probability measure \(u_t^\varepsilon(y)j(z)\dd y\dd z\) gives
\begin{align}
 e^{-v_t^\varepsilon(x)}
 &\le \iint |x-y-\varepsilon z|^{2s}
                     u_t^\varepsilon(y)j(z)\dd z\dd y \nonumber\\
 &\le C_s\big(1+|x|^2+M_2(t)\big). \label{jensen}
\end{align}
The integrand in the second line is integrable by the preceding fixed-system estimate, and the constant is independent of \(\varepsilon\le1\). As a consequence the time integral of the expected squared amplitude is finite. The second-moment identity for \eqref{ref} can therefore be used in the form
\[
 M_2(t)=M_2(0)+d\int_0^t \E A(v_r^\varepsilon(Y(r)))^2\dd r .
\]
The term pairing \(\xi_i\) with the stochastic integral has expectation zero by conditioning on the initial sigma field. Substituting \eqref{jensen} gives
\[
 M_2(t)\le M_2(0)+C_{d,s}\int_0^t(1+M_2(r))\dd r .
\]
This time Gr\"onwall's bound for \(M_2\) is independent of the particular system. Returning to \eqref{jensen} gives \(A(v_t^\varepsilon(x))^2\le C_T w(x)^2\) uniformly. Repeating the stopped \(f_m\) calculation with this bound in \eqref{laptest} proves \eqref{refmom}. The argument uses the quadratic time integral along a path only for the preliminary finiteness step.
\end{proof}

\paragraph{Formalization.}
The accompanying Lean 4 project is stated in \cite{RBM2}. The Lean declaration \code{uniform\_trajectory\_for\_response} is Theorem~\ref{main}. Its \code{SequentialRateWindow} gives \eqref{low}--\eqref{high}. Expanding \code{UniformTrajectory} gives the quantifiers in \eqref{target}. The fields \code{Coupling.particle\_eq} and \code{Coupling.reference\_eq} give \eqref{rbm} and \eqref{ref}. The formal proof of the stopped moment bound works with conditional Gaussian moments on localized dyadic sums. The maximal inequality in Section~\ref{ideas} is a probabilistic presentation of the argument, with an additional supremum estimate in Proposition~\ref{powerBound}. Section~\ref{laws} derives the marginal consequences on paper. In particular \eqref{continuumbias} is an additional hypothesis for \eqref{conditional-law}.

The declarations \code{newton\_envelope} and \code{screened\_envelope} check the Green kernels. For the planar logarithm the strength ranges appear in \code{uniform\_planar\_newton} and \code{uniform\_bounded\_response\_planar}. From the project root, \code{lake env lean checks/Audit.lean} checks the equations, the main declarations and their axiom dependencies.

\paragraph{Acknowledgment.}
OpenAI Codex assisted with the mathematical exposition and the Lean formalization.

\end{document}